\documentclass[11pt,a4paper]{article}

\usepackage[T1]{fontenc}
\usepackage{lmodern}
\usepackage[margin=27mm]{geometry}
\usepackage{microtype}
\usepackage{mathtools,amssymb,amsthm}
\usepackage{booktabs}
\usepackage{tikz}
\usepackage[colorlinks=true,linkcolor=black,citecolor=blue!55!black,urlcolor=blue!55!black]{hyperref}

\definecolor{ink}{HTML}{23394F}
\definecolor{chordink}{HTML}{718CA8}
\definecolor{blueink}{HTML}{225CB5}
\definecolor{purpleink}{HTML}{A03873}
\definecolor{greenink}{HTML}{08786C}
\hypersetup{
  pdftitle={Concurrency of Opposite Circumcenter Lines in a Cyclic Hexagon},
  pdfauthor={Ziqiang Shi, Weiyu Li, Lei Chen},
  pdfsubject={Euclidean geometry of a cyclic hexagon},
  pdfkeywords={cyclic hexagon, circumcenter, concurrency, radical axis}
}

\newtheorem{theorem}{Theorem}
\newtheorem{proposition}[theorem]{Proposition}
\newtheorem{corollary}[theorem]{Corollary}
\theoremstyle{definition}
\newtheorem{example}{Example}
\numberwithin{equation}{section}

\title{\bfseries Concurrency of Opposite Circumcenter Lines\\ in a Cyclic Hexagon}
\author{Ziqiang Shi \and Weiyu Li \and Lei Chen}
\date{}

\begin{document}
\maketitle

\begin{abstract}
Let \(ABCDEF\) be a strictly convex hexagon. On each side, form a triangle by taking the intersection of two short diagonals as its third vertex. For the side \(AB\), this intersection is \(AC\cap BF\). We prove that when the six vertices lie on a circle, the three lines joining circumcenters of triangles on opposite sides meet at a unique finite point. The proof identifies these lines as pairwise equality loci of three real affine functions. These functions also give a radical-axis interpretation and identify a long-diagonal intersection on each line. An exact counterexample shows that strict convexity alone does not guarantee concurrence.
\end{abstract}

\section{Introduction}

The circumcenters of triangles constructed on the sides of a cyclic hexagon give rise to several concurrency theorems. In Dao's six-circumcenter theorem, the triangle on \(AB\) has third vertex \(FA\cap BC\), and the other five triangles are obtained by cyclically changing the labels. Dao's account dates the original problem to 2013. Dergiades gave a complex-coordinate proof in 2014, and Cohl gave a synthetic proof in the same year. Nguyen later gave another proof using Ceva's theorem \cite{dao,dergiades,cohl,nguyen}.

In the construction studied here, the triangle on \(AB\) has third vertex \(AC\cap BF\), an intersection of short diagonals. The six triangles are well defined for every strictly convex hexagon. The initial conjecture asserted that the three lines joining opposite circumcenters would always concur. Example~\ref{ex:convex} refutes this assertion, and Theorem~\ref{thm:main} proves it under the hypothesis of cyclicity.

Ngo investigated related properties of the circles in Dao's construction. Warren obtained another concurrency by taking the center of the original circle as the common third vertex of the six triangles. Proposition~\ref{prop:diagonals} gives incidences for the short-diagonal construction and makes the connection with a lemma of Cohl recorded by Nguyen \cite{ngo,warren,nguyen}.

\section{Construction and main result}

Let \(V_0,\ldots,V_5\) be the vertices \(A,B,C,D,E,F\) in boundary order, with indices taken modulo \(6\). For each \(i\), define
\begin{equation}\label{eq:construction}
X_i=V_iV_{i+2}\cap V_{i-1}V_{i+1},
\qquad
U_i=\text{circumcenter of }\triangle V_iV_{i+1}X_i.
\end{equation}
Here a pair of vertex symbols denotes the segment when taking the intersection in \eqref{eq:construction}, and denotes its supporting line elsewhere. The four vertices \(V_{i-1},V_i,V_{i+1},V_{i+2}\) form a strictly convex quadrilateral. The two segments in \eqref{eq:construction} are its diagonals, so \(X_i\) is strictly inside the hexagon and off the line \(V_iV_{i+1}\). In particular, all six triangles are nondegenerate.

We use the following names for the intersections and circumcenters.
\begin{center}
\begin{tabular}{@{}c@{\quad}cccccc@{}}
\toprule
Side          & \(AB\) & \(BC\) & \(CD\) & \(DE\) & \(EF\) & \(FA\) \\
Intersection  & \(M\)  & \(H\)  & \(I\)  & \(J\)  & \(K\)  & \(L\)  \\
Circumcenter  & \(N\)  & \(S\)  & \(R\)  & \(Q\)  & \(P\)  & \(O\)  \\
\bottomrule
\end{tabular}
\end{center}

\begin{theorem}\label{thm:main}
If \(V_0,\ldots,V_5\) are distinct points of a circle in boundary order, the three lines \(U_iU_{i+3}\), \(i=0,1,2\), are well defined, are pairwise nonparallel, and meet at a unique finite point \(T\). In the named notation these lines are \(NQ\), \(OR\), and \(PS\).
\end{theorem}

\begin{figure}[tbp]
\centering
\begin{tikzpicture}[line cap=round,line join=round,every node/.style={font=\small}]
  \begin{scope}[scale=2.3,name prefix=left-]
    \foreach \letter/\cx/\cy in {A/1.0000000/0.0000000, B/0.4539905/0.8910065, C/-0.7986355/0.6018150, D/-0.9396926/-0.3420201, E/-0.2249511/-0.9743701, F/0.5735764/-0.8191520, H/-0.1269185/0.3770617, I/-0.5731419/-0.0177235, J/-0.3922878/-0.5146162, K/0.1414666/-0.6829083, L/0.5417828/-0.3644824, M/0.5047073/0.1657226}
      \coordinate (\letter) at (\cx,\cy);
    \fill[blueink!7] (A)--(B)--(C)--(D)--(E)--(F)--cycle;
    \fill[blueink!15] (H)--(I)--(J)--(K)--(L)--(M)--cycle;
    \draw[chordink,densely dashed,line width=.6pt] (0,0) circle[radius=1];
    \foreach \first/\second in {A/C,B/D,C/E,D/F,E/A,F/B}
      \draw[chordink,line width=.65pt] (\first)--(\second);
    \draw[ink,line width=.9pt] (A)--(B)--(C)--(D)--(E)--(F)--cycle;
    \foreach \letter/\pos in {A/right,B/above right,C/above left,D/left,E/below,F/below right}
      \fill[ink] (\letter) circle[radius=.025] node[\pos,inner sep=2pt] {\(\letter\)};
    \foreach \letter/\pos in {H/above,I/above left,J/below left,K/below,L/right,M/above right}
      \fill[ink!80] (\letter) circle[radius=.020] node[\pos,inner sep=1.5pt] {\(\letter\)};
  \end{scope}
  \begin{scope}[xshift=7.0cm,scale=1.65,name prefix=right-]
    \foreach \letter/\cx/\cy in {A/1.0000000/0.0000000, B/0.4539905/0.8910065, C/-0.7986355/0.6018150, D/-0.9396926/-0.3420201, E/-0.2249511/-0.9743701, F/0.5735764/-0.8191520, H/-0.1269185/0.3770617, I/-0.5731419/-0.0177235, J/-0.3922878/-0.5146162, K/0.1414666/-0.6829083, L/0.5417828/-0.3644824, M/0.5047073/0.1657226, N/0.9115287/0.5585855, O/1.0682820/-0.5561124, P/0.2266606/-1.1660679, Q/-0.8249314/-0.9324154, R/-1.0550573/0.1576794, S/-0.2558049/1.1080128, T/0.0226809/-0.2046182}
      \coordinate (\letter) at (\cx,\cy);
    \draw[chordink!45,densely dashed,line width=.55pt] (0,0) circle[radius=1];
    \draw[chordink!68,line width=.65pt] (A)--(B)--(C)--(D)--(E)--(F)--cycle;
    \foreach \first/\second in {A/C,B/D,C/E,D/F,E/A,F/B}
      \draw[chordink!35,line width=.45pt] (\first)--(\second);
    \foreach \letter/\rad/\shade in {N/0.5655484/blueink, O/0.5602887/purpleink, P/0.4906130/greenink, Q/0.6014455/blueink, R/0.5128437/purpleink, S/0.7422272/greenink}
      \draw[\shade!43,line width=.65pt] (\letter) circle[radius=\rad];
    \foreach \first/\second/\shade in {N/Q/blueink,O/R/purpleink,P/S/greenink}
      \draw[\shade,line width=1.35pt] (\first)--(\second);
    \foreach \letter/\shade/\pos in {N/blueink/above right,Q/blueink/below left,
        O/purpleink/below right,R/purpleink/left,P/greenink/below right,S/greenink/above}
      \fill[\shade] (\letter) circle[radius=.031] node[\pos,inner sep=2pt] {\(\letter\)};
    \fill[white] (T) circle[radius=.047];
    \fill[ink] (T) circle[radius=.035] node[above right,xshift=1pt,yshift=2pt,inner sep=1.5pt,fill=white] {\(T\)};
  \end{scope}
\end{tikzpicture}
\caption{The short-diagonal intersections (left) and the six triangle circumcircles (right). The three opposite circumcenter lines meet at \(T\). The selected vertices have arguments \(0^\circ,63^\circ,143^\circ,200^\circ,257^\circ,305^\circ\) on the unit circle in the order \(A,\ldots,F\).}
\label{fig:construction}
\end{figure}
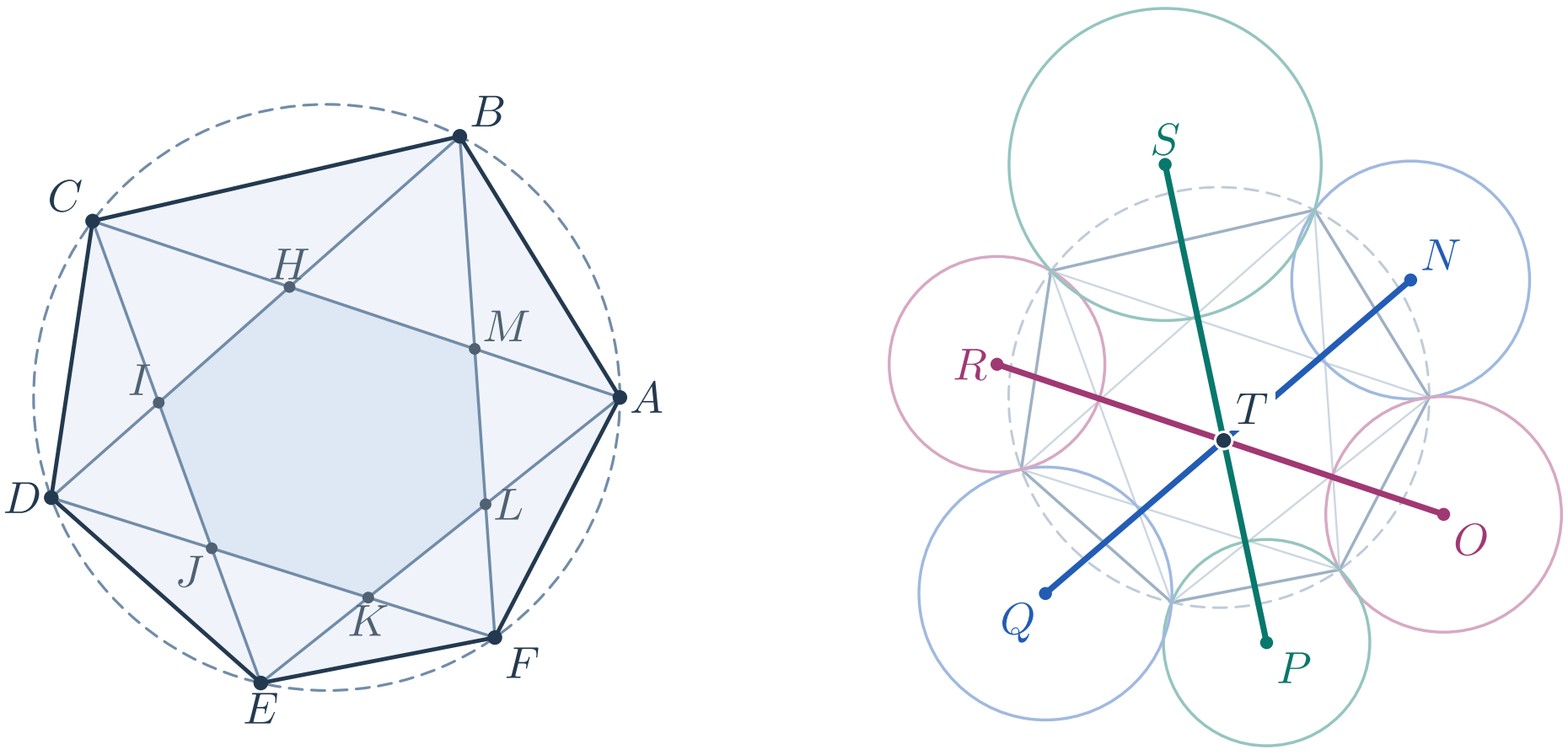

\section{Proof of the main theorem}

Normalize the circumcircle of \(ABCDEF\) to the unit circle by a similarity. Lowercase letters denote the complex coordinates of the corresponding uppercase points. For two planar vectors we write \(\langle\cdot,\cdot\rangle\) for their real Euclidean inner product.

\subsection{Directions of the circumcenters}\label{sec:directions}

Since \(A\) and \(B\) are on the unit circle, their perpendicular bisector passes through the origin. Let \(\nu_{AB}\) be the outward unit normal to the side \(AB\). Then \(n=\lambda\nu_{AB}\) for some real \(\lambda\). The equality \(\lvert n-a\rvert^2=\lvert n-m\rvert^2\) gives
\begin{equation}\label{eq:positive}
2\lambda\langle\nu_{AB},a-m\rangle=1-\lvert m\rvert^2>0.
\end{equation}
The point \(M\) is strictly inside the unit disk and strictly on the inner side of \(AB\), so \(\langle\nu_{AB},a-m\rangle>0\). It follows that \(\lambda>0\). Cycling the labels places each circumcenter on the outward normal ray from the origin associated with its side.

The six rays are distinct and occur in the same boundary order as the sides, namely \(N,S,R,Q,P,O\). Every gap between consecutive rays is an exterior angle of the strictly convex hexagon and lies strictly between \(0\) and \(\pi\). Consequently the circumcenters lie on both sides of any line through the origin.

Suppose the three opposite circumcenter lines all had the same direction. Orthogonal projection onto a normal to this direction would give equal scalar projections for the two centers in each opposite pair. There would therefore be one pair with positive projections and another pair with negative projections. The rays of any two opposite pairs alternate in the circular order. The two rays with positive projections lie in one open semicircle of directions, while the two with negative projections lie in the opposite open semicircle. This precludes alternation. Thus at least two of the three lines have different directions.

\subsection{Circumcenter coordinates}

The line through two distinct unit points \(a,c\) has equation
\begin{equation}\label{eq:chord}
z+ac\overline z=a+c.
\end{equation}
Indeed, the equation holds at \(a,c\), and its linear part has real kernel of dimension one. Its normal direction satisfies \(v=ac\overline v\). Applying \eqref{eq:chord} to \(AC\) and \(BF\) at \(M\) and subtracting gives
\begin{equation}\label{eq:m}
\overline m=\frac{a+c-b-f}{ac-bf}.
\end{equation}
The denominator is nonzero because the two chords meet transversely.

The perpendicular bisector of \(AB\) gives \(n=ab\overline n\). The perpendicular bisector of \(AM\) is normal to \(AC\) and passes through \((a+m)/2\), so
\[
n-ac\overline n
=\frac{a+m-ac(\overline a+\overline m)}2
=m-c,
\]
where the last equality uses \eqref{eq:chord}. Substituting \(n=ab\overline n\) and \(m-c=a(1-c\overline m)\), then using \eqref{eq:m}, yields
\begin{equation}\label{eq:n}
\overline n=\frac{1-c\overline m}{b-c}=\frac{c-f}{ac-bf},
\qquad n=ab\overline n.
\end{equation}
The local calculation is an instance of the general circumcenter formula in Dergiades's proof of Dao's theorem \cite[Lemma~1]{dergiades}.

The shift by three vertices sends \(N\) to \(Q\), hence
\begin{equation}\label{eq:q}
\overline q=\frac{f-c}{df-ec}=\frac{c-f}{ce-df},
\qquad q=de\overline q.
\end{equation}

\subsection{Three affine equations}

Set \(X=ac-bf\), \(Y=ce-df\), and \(u=c-f\). The line through the two distinct points \(n\) and \(q\) is given by
\[
\det\begin{pmatrix}
z&\overline z&1\\
n&\overline n&1\\
q&\overline q&1
\end{pmatrix}=0.
\]
Using \eqref{eq:n} and \eqref{eq:q} to scale the second and third rows by \(X/u\) and \(Y/u\), respectively, gives
\begin{equation}\label{eq:nq}
(X-Y)z+(abY-deX)\overline z=(ab-de)(c-f).
\end{equation}
Write \(\Pi=abcdef\), and choose a square root \(h\) of \(\Pi\). Because the vertex coordinates have unit modulus, \(abY-deX=\Pi\,\overline{(X-Y)}\). Define
\[
\begin{array}{lll}
B_0=ac+df,& B_1=ce+fb,& B_2=ea+bd,\\
K_0=abc+def,& K_1=cde+fab,& K_2=efa+bcd,
\end{array}
\]
and the real affine functions
\begin{equation}\label{eq:functions}
\Phi_j(z)=\frac{B_jz+\Pi\,\overline{B_j}\,\overline z-K_j}{h},
\qquad j=0,1,2.
\end{equation}
The functions are real-valued because \(\lvert h\rvert=1\), \(h^2=\Pi\), and \(K_j=\Pi\overline{K_j}\). In \eqref{eq:nq},
\[
X-Y=B_0-B_1,\qquad (ab-de)(c-f)=K_0-K_1.
\]
Thus the equation of \(NQ\) is \(\Phi_0=\Phi_1\).

Cycling the labels by two vertices sends \((N,Q)\) to \((R,O)\) and sends \((B_0,B_1,B_2)\) and \((K_0,K_1,K_2)\) to their cyclic shifts. Cycling again sends \((R,O)\) to \((P,S)\). The resulting three equations are
\begin{equation}\label{eq:three}
NQ:\ \Phi_0=\Phi_1,\qquad
OR:\ \Phi_1=\Phi_2,\qquad
PS:\ \Phi_2=\Phi_0.
\end{equation}
The three real defining equations in \eqref{eq:three} sum to zero when written with all terms on the left. If two lines shared a direction, their normal vectors would be proportional, forcing the third line to have that direction as well. Section~\ref{sec:directions} rules this out. Thus the lines are pairwise nonparallel, and the unique intersection of any two satisfies the third equation. This proves Theorem~\ref{thm:main}.

\section{Long diagonals and radical axes}

\begin{proposition}\label{prop:diagonals}
Under the hypotheses of Theorem~\ref{thm:main}, the lines \(NQ,OR,PS\) pass through \(AD\cap BE,\ AD\cap CF,\ BE\cap CF\), respectively.
\end{proposition}

\begin{proof}
Put \(W=ace+bdf\). The products defining \(B_0\) satisfy
\[
\Pi\overline{B_0}=be\,B_0,\qquad K_0+W=B_0(b+e).
\]
Together with the two cyclic shifts, these identities give
\begin{align}
h\Phi_0(z)-W &= B_0(z+be\,\overline z-b-e),\label{eq:be}\\
h\Phi_1(z)-W &= B_1(z+ad\,\overline z-a-d),\label{eq:ad}\\
h\Phi_2(z)-W &= B_2(z+cf\,\overline z-c-f).\label{eq:cf}
\end{align}
By \eqref{eq:chord}, the right sides vanish on \(BE,AD,CF\), respectively. In particular, \(\Phi_0=\Phi_1\) at \(AD\cap BE\), which places that intersection on \(NQ\) by \eqref{eq:three}. The other two incidences follow from the other two equalities in \eqref{eq:three}.
\end{proof}

The first incidence is also a direct instance of Cohl's lemma as recorded by Nguyen \cite[Lemma~3]{nguyen}. In that lemma, substitute \((C,A,B,F,D,E)\) for its \((A,B,C,A',B',C')\). The two triangles in the lemma become \(ABM\) and \(DEJ\), and the two marked chords become \(AD\) and \(BE\). Cycling the labels gives the other two incidences. If the three long diagonals themselves concur, Proposition~\ref{prop:diagonals} identifies their common point with that of the circumcenter lines.

The same calculation realizes the three lines as radical axes. Let \(\Omega\) be the unit circumcircle. For \(j=0,1,2\), take a circle \(\Gamma_j\) centered at \(s_j=h\overline{B_j}\) through one endpoint of the corresponding chord \(BE,AD,CF\). If the two endpoint coordinates are \(\xi,\eta\), the identity \(\Pi\overline{B_j}=\xi\eta B_j\) implies \(s_j=\xi\eta\overline{s_j}\), so \(\Gamma_j\) also passes through the other endpoint. Its power difference from \(\Omega\) is
\[
\operatorname{Pow}_{\Gamma_j}(z)-\operatorname{Pow}_{\Omega}(z)
=-\overline{s_j}(z-\xi)-s_j(\overline z-\overline\xi)
=-\Phi_j(z)+W/h,
\]
where the final equality uses \eqref{eq:be}--\eqref{eq:cf}. Thus \eqref{eq:three} gives exactly the three pairwise radical axes of the auxiliary circles. The point \(T\) is their radical center.

\section{An exact counterexample without cyclicity}

\begin{example}\label{ex:convex}
Consider the vertices in the order
\[
A=(0,0),\quad B=(1,0),\quad C=(2,1),\quad
D=(4,4),\quad E=(-1,2),\quad F=(-2,1).
\]
For each directed edge \(XY\) in boundary order, the minimum of \(\det(Y-X,V-X)\) over the other four vertices \(V\) is positive. In the order \(AB,BC,CD,DE,EF,FA\), the minima are \(1,1,1,3,3,1\). Hence each edge supports the convex hull and the vertices form a strictly convex hexagon.

The following values come from intersecting pairs of short diagonals and then solving two perpendicular-bisector equations per triangle.
\begin{center}
\begin{tabular}{@{}lll@{}}
\toprule
Triangle & Short-diagonal intersection & Circumcenter\\
\midrule
\(ABM\) & \(M=(2/5,1/5)\)     & \(N=(1/2,-1/2)\)\\
\(BHC\) & \(H=(8/5,4/5)\)     & \(S=(5/2,-1/2)\)\\
\(ICD\) & \(I=(9/5,16/15)\)   & \(R=(5/2,17/6)\)\\
\(EJD\) & \(J=(-2/5,9/5)\)    & \(Q=(1/2,11/2)\)\\
\(FKE\) & \(K=(-4/5,8/5)\)    & \(P=(-3/2,3/2)\)\\
\(ALF\) & \(L=(-1/5,2/5)\)    & \(O=(-3/2,-1/2)\)\\
\bottomrule
\end{tabular}
\end{center}
For example, the perpendicular bisector of \(AB\) gives \(N_x=1/2\), and equating the squared distances to \(A\) and \(M\) gives \(N_y=-1/2\).

The line \(NQ\) has equation \(x=1/2\). It meets \(OR\) and \(PS\) at their respective midpoints, which are
\[
NQ\cap OR=(1/2,7/6),\qquad NQ\cap PS=(1/2,1/2).
\]
These points differ, so the three lines are not concurrent.
\end{example}

\section{An affine consequence}

\begin{corollary}
Let \(ABCDEF\) be a strictly convex hexagon inscribed in an ellipse \(\mathcal E\). For each of the six triangles in \eqref{eq:construction}, take the ellipse through its three vertices that has the same eccentricity and parallel corresponding axes as \(\mathcal E\). The three lines joining opposite ellipse centers meet at a unique point.
\end{corollary}

\begin{proof}
An invertible affine map that sends \(\mathcal E\) to a circle sends every ellipse of the prescribed shape and orientation to a circle. In these coordinates each triangle has a unique circumcircle, which also proves existence and uniqueness of its prescribed ellipse. The map preserves line intersections and carries centers to centers. The conclusion follows from Theorem~\ref{thm:main} and the inverse affine map.
\end{proof}

\section*{Acknowledgments}

AI assistance played a substantial role in developing this work. It helped test the initial conjecture, find and check an exact counterexample, and develop and verify the complex-coordinate proof of the cyclic case. It also helped identify related literature, prepare the geometric figure, and draft and revise the manuscript. The proof and coordinate calculations are given explicitly so that they can be checked independently.

\section*{Afterword}

We first posed this conjecture during our middle- and high-school years. Returning to it years later and finding a proof of the cyclic case with the help of AI felt both meaningful and surprising. The original question had stayed with us, and we could now give a precise account of where the conjecture held and where it failed. We wrote this paper to record the mathematics and to remember the years in which we first asked the question.


\begin{thebibliography}{9}

\bibitem{dao}
O. T. Dao, \emph{Dao's theorem on six circumcenters associated with a cyclic hexagon}, MathOverflow, 20 March 2016.
\href{https://mathoverflow.net/questions/234053}{Author's account}.

\bibitem{dergiades}
N. Dergiades, \emph{Dao's theorem on six circumcenters associated with a cyclic hexagon},
Forum Geometricorum \textbf{14} (2014), 243--246.
\href{https://www.cut-the-knot.org/m/Geometry/AnotherSevenCircles.shtml}{Proof reproduced at Cut-the-Knot}.

\bibitem{cohl}
T. Cohl, \emph{A purely synthetic proof of Dao's theorem on six circumcenters associated with a cyclic hexagon},
Forum Geometricorum \textbf{14} (2014), 261--264.

\bibitem{nguyen}
Nguyen Tien Dung, \emph{A simple proof of Dao's theorem on six circumcenters},
Global Journal of Advanced Research on Classical and Modern Geometries
\textbf{6} (2017), no.~1, 58--61.
\href{https://geometry-math-journal.ro/pdf/Volume6-Issue1/6.pdf}{Full text}.

\bibitem{ngo}
Q. D. Ngo, \emph{Some problems around the Dao's theorem on six circumcenters associated with a cyclic hexagon configuration},
International Journal of Computer Discovered Mathematics \textbf{1} (2016), no.~2, 40--47.
\href{https://www.journal-1.eu/2016-2/Ngo-Quang-Duong-Dao-theorem-pp.40-47.pdf}{Full text}.

\bibitem{warren}
B. L. Warren, \emph{A certain point associated to a cyclic hexagon},
International Journal of Computer Discovered Mathematics \textbf{8} (2023), 103--104.
\href{https://www.journal-1.eu/2023/18.\%20Benjamin\%20Warren.\%20A\%20Certain\%20Point\%20Associated\%20to\%20a\%20Cyclic\%20Hexagon\%2C\%20pp.\%20103-104..pdf}{Full text}.

\end{thebibliography}
\end{document}